\documentclass[11pt,reqno]{amsart}

\usepackage{amssymb}
\usepackage{amsthm}
\usepackage{amsmath}
\usepackage[inline]{enumitem}
\PassOptionsToPackage{hyphens}{url}\usepackage{hyperref}
\usepackage{fancyhdr}
\usepackage{mathrsfs}
\usepackage{stmaryrd}
\usepackage{xcolor}
\usepackage{cite}
\theoremstyle{definition}

\newtheorem{theorem}{Theorem}[section]
\newtheorem{lemma}[theorem]{Lemma}

\theoremstyle{definition}

\newtheorem{example}[theorem]{Example}

\newtheorem{questions}[theorem]{Questions}

\newtheorem*{conjecture*}{Conjecture}
\newtheorem*{problem*}{Problem}
\newtheorem*{question*}{Question}

\definecolor{blue-url}{RGB}{0,0,100}
\definecolor{red-url}{RGB}{100,0,0}
\definecolor{green-url}{RGB}{0,100,0}
\definecolor{light-yellow}{RGB}{255,255,128}
\definecolor{light-blue}{RGB}{193,255,255}
\definecolor{light-red}{RGB}{239,83,80}

\hypersetup{
	pdftitle={On the isomorphism problem for finite power semigroups},
	pdfauthor={Li, Tringali, and Wang},
	pdfmenubar=false,
	pdffitwindow=true,
	pdfstartview=FitH,
	colorlinks=true,
	linkcolor=blue-url,
	citecolor=green-url,
	urlcolor=red-url
}

\renewcommand{\emptyset}{\varnothing}
\renewcommand{\setminus}{\smallsetminus}
\renewcommand{\,}{\kern 0.1em}

\providecommand\llb{\llbracket}
\providecommand\rrb{\rrbracket}

\newcommand{\evid}[1]{\textsf{#1}}

\newcommand{\PP}{\mathcal P}
\newcommand{\oo}{\Delta}

\title{On the isomorphism problem for finite power semigroups}

\author{Lingxi Li}
\address{(L.~Li) School of Mathematical Sciences, Hebei Normal University | Shijiazhuang, Hebei province, 050024 China}
\email{lingxili.hebnu@gmail.com}

\author{Salvatore Tringali}
\address{(S.~Tringali) School of Mathematical Sciences, Hebei Normal University | Shijiazhuang, Hebei province, 050024 China}
\email{salvo.tringali@gmail.com}
\urladdr{https://salvo-tringali.github.io/home/}

\author{Chen Wang}
\address{(C.~Wang) School of Mathematical Sciences, Hebei Normal University | Shijiazhuang, Hebei province, 050024 China}
\email{chen.wang.hebnu@outlook.com}

\date{}

\begin{document}
\begin{abstract}
The (large) power semigroup of a semigroup $S$ is the semigroup of all non-empty subsets of $S$, equipped with the setwise extension of its operation.

A long-standing problem independently attributed to Schein and Tamura dating back to the 1960s asks whether any isomorphism between the power semigroups of two finite semigroups $H$ and $K$ implies an isomorphism between $H$ and $K$. We provide a counterexample.
\end{abstract}

\maketitle

% Main body
\section{Introduction}\label{sec:introduction}

Let $S$ be a semigroup (see the end of the section for terminology and notation). As usual, we define the setwise product of two sets $X, Y \subseteq S$ by
\[
(X, Y) \mapsto XY := \{xy: x \in X,\ y \in Y\},
\]
Under this operation, the non-empty subsets of $S$ form a semigroup $\PP(S)$, called the \evid{large power semigroup} of $S$. The following problem is probably the most long-standing open problem in this area (here and throughout, $\cong$ denotes
semigroup isomorphism):

\begin{problem*}
Let $H$ and $K$ be finite semigroups with $\mathcal P(H) \cong \mathcal P(K)$. Is $H \cong K$?
\end{problem*}

We trace the history of the problem in the following subsection, and we prove that the problem has a negative answer in Section~\ref{sec:counterexample}, based on a pair of preliminaries lemmas that we prove in Sections~\eqref{sect:2} and \ref{sect:03}.

\subsection*{Background and historical remarks}
\label{sec:history}

The systematic investigation of power semigroups began with Tamura and Shafer~\cite{Tam-Sha-1967} in the late 1960s. After a period of intense activity from the 1970s through the 1990s, interest in the topic waned. In recent years, however, research on the subject has regained momentum, with a growing body of work addressing a broad range of
questions, notably including the study of automorphism groups~\cite{Tri-Yan2025(b), Tri-Wen-2026(a), Rago26(b), Tri-Wen-2026(b), Wong2026}, isomorphism problems~\cite{Bie-Ger-22, Tri-Yan2025(a), GarSan-Tri-24(a), Rago26(a),
Rago26(c), Tri-Yan2026(a)}, and arithmetic properties~\cite{Fa-Tr18, Ant-Tri-PJM2018, Bie-Ger-22, Co-Tr-26(a)}. We refer the reader to \cite{Tri-AMM2027} for a survey of these recent developments.
%, while noting that Byrd et al.~had already made significant contributions to the study of the automorphism groups of \textit{finitary} power semigroups several decades earlier~\cite{Byr-Llo-Ped-Ste-1977, Byr-Llo-Men-Tel-1978, Byr-Llo-Ste-1982, Byr-Llo-Ped-Ste-1984}.

Tamura, in particular, maintained a lifelong interest in the following question .

\begin{questions}
\label{que:tamura-shafer}
Let $\mathcal O$ be a class of semigroups. Prove or disprove that, for all $H, K \in \mathcal O$, we have  $\mathcal P(H) \cong \mathcal P(K)$ if and only if $H \cong K$.
\end{questions}

The converse implication is trivial. Indeed, an isomorphism $\phi \colon H \to K$ induces an isomorphism $\phi^\ast \colon \mathcal P(H) \to \mathcal P(K)$ that sends a non-empty $X \subseteq H$ to its direct image under $f$.

A class $\mathcal{O}$ of semigroups is \evid{globally determined} if Question~\ref{que:tamura-shafer} has a positive answer for $\mathcal{O}$. The term derives from the fact that, in the older literature, large power semigroups were also called \evid{globals}. In keeping with this terminology, for semigroups $H$ and $K$, an isomorphism from $\mathcal P(H)$ to $\mathcal P(K)$ is still sometimes referred to as a \evid{global isomorphism} from $H$ to $K$. 

While the class of all semigroups is not globally determined~\cite{Mog-1973}, several important subclasses are, including groups~\cite{Sha-1967}, semilattices~\cite[p.~218]{Kob-1984}, Clifford semigroups~\cite[Theorem~4.7]{Gan-Zha-2014}, and, more generally, inverse semigroups~\cite{Liu-Tri-2026(b)}. In each of these cases, the proof establishes a stronger conclusion: every global isomorphism maps singletons to singletons and hence induces an isomorphism between the underlying semigroups. 

The history of
the isomorphism problem for finite power semigroups is complicated by conflicting accounts of the status of
a purported proof announced by Takayuki Tamura in 1987.

Tamura's contribution, ``On the recent results in the study of power
semigroups'', appeared in the proceedings of a 1986 conference
\cite[pp.~191--200]{Tamura1987}. Its abstract describes the
isomorphism result for finite semigroups as being reported without
proof, and points to three other works for detailed proofs. The
introduction likewise says that, because of space limitations, only
an outline of the proof would be given. The three references are
listed in the bibliography as preprints or as work in preparation:
two concern power semigroups of finite $0$-simple semigroups, while
the third is entitled ``The class of finite semigroups is globally
determined'' and is marked ``in preparation''. A further preprint in
the same bibliography concerns the power semigroup of the group of
integers. None of these four items appears as a publication in
the bibliography compiled for Tamura's 90th birthday
\cite{HamiltonNordahl2009}.

The body of the 1987 contribution does state the theorem that the
class of finite semigroups is globally determined and divides the
proof into the cases of finite nil and finite non-nil semigroups. The
non-nil case is described there as complicated. In that part of the
argument, Tamura invokes a technical lemma and two propositions
without supplying their proofs. Although the paper contains a proof-like outline, it is difficult to assess the correctedness of the conclusion, as the argument appear rather abridged.

An anecdote in Hamilton and Nordahl's 2009 tribute helps explain the
background to Tamura's work \cite[p.~5]{HamiltonNordahl2009}. One of
the authors recalls attending Tamura's Tuesday seminars in the 1980s,
where Tamura would often arrive with a newly typed version of his
work on power semigroups. The material was so structurally complex
that it overwhelmed many of those discussing it. The same
authors recount a conversation over coffee at a semigroup conference
with Peter Jones. In particular, the story goes that that Tamura had been sending Jones copies after copies of his writings on the isomorphism problem for finite power semigroups and Jones wondered whether he should read each one or wait
for a final version. The tribute concludes that the isomorphism problem for finite semigroups remained open.

Two further pieces of evidence testify that the problem was not settled in Tamura's work. First, Kenya Yamaoka's 1989 doctoral thesis, written under
Tamura's supervision, proves that the class of finite \textit{regular}
semigroups is globally determined. In its introduction, Yamaoka
presents the isomorphism problem for finite power semigroups as a conjecture attributed to Boris Schein and Tamura
\cite{Yamaoka1989}. Second, Tamura and Yamaoka's joint note published
in 1990 opens by discussing that same conjecture \cite{TamuraYamaoka1990}. This appears to indicate
that Tamura himself still regarded the problem as open in 1989, notwithstanding the 1987 announcement.

\subsection*{Generalities.} We denote by $\mathbb N$ the (set of) non-negative integers, by $\mathbb N^+$ the positive integers, by $2^X$ the power set of a set $X$, and by $|X|$ the cardinality of $X$.

We refer to~\cite{How-1995} for background on semigroup theory. All morphisms are understood to be semigroup homomorphisms. A semigroup $S$ is a \evid{semigroup with zero} if it has an element $0_S$ such that $x \, 0_S = 0_S \, x = 0_S$ for all $x \in S$. A semigroup with zero is \evid{nilpotent} if there exists an integer $n \ge 1$ such that every product of $n$ elements is zero. The least such $n$ is called the \evid{nilpotency index} of the semigroup, and for this minimal value of $n$ the semigroup is said to be \evid{$n$-nilpotent}.

Any further notation or terminology, if not explained when first introduced, is standard or should be clear from the context. 
\section{An equivariant bijection}
\label{sect:2}

Let $G$ be a group, and let $\gamma \colon G \times S \to S$ be a
(left) action of $G$ on a set $S$. For each $g \in G$, we denote by
$\gamma_g$ the map $S \to S \colon x \mapsto \gamma(g, x)$. Moreover, for each $x \in S$, we let
\[
\operatorname{Stab}_\gamma(x)
:= \{g \in G: \gamma_g(x) = x\}.
\]
be the \evid{stabilizer} of $x$ under $\gamma$. It is a basic fact that $\operatorname{Stab}_\gamma(x)$ is a subgroup of $G$. Accordingly, for each subgroup $H \le G$, we define
\[
\mathfrak S_\gamma(H)
:= \{x \in S : \operatorname{Stab}_\gamma(x) = H\}.
\]
Since every $x \in S$ has a unique stabilizer, the non-empty sets
$\mathfrak S_\gamma(H)$ form a partition of $S$ as $H$ ranges over the subgroups of $G$. With these preliminaries in mind, we prove our first lemma.

\begin{lemma}
\label{lem:01}
Let $\alpha$ and $\beta$ be actions of an abelian group $G$ on finite
sets $S$ and $T$, respectively. Suppose that
\begin{equation}
\label{lem:01:eq01}
|\mathfrak S_\alpha(H)| = |\mathfrak S_\beta(H)|,
\qquad\text{for every }
H \le G.
\end{equation}
Then there exists a bijection $f \colon S \to T$ such that
\[
f(\alpha_g(x)) = \beta_g(f(x)),
\qquad\text{for all }
g \in G\text{ and }x \in S.
\]
\end{lemma}

\begin{proof}
Since $G$ is abelian, all elements in a given orbit have the same
stabilizer. Hence, for each subgroup $H \le G$, both
$\mathfrak S_\alpha(H)$ and $\mathfrak S_\beta(H)$ are unions of
orbits of cardinality $[G:H]$.

Let $\Omega_\alpha(H)$ and $\Omega_\beta(H)$ denote the families of
$G$-orbits contained in $\mathfrak S_\alpha(H)$ and
$\mathfrak S_\beta(H)$, respectively. If $\mathfrak S_\alpha(H)$ is
non-empty, then $[G:H]$ is finite, since $S$ is finite. Thus, by Eq.~\eqref{lem:01:eq01},
\[
|\Omega_\alpha(H)|
= \frac{|\mathfrak S_\alpha(H)|}{[G:H]}
= \frac{|\mathfrak S_\beta(H)|}{[G:H]}
= |\Omega_\beta(H)|.
\]
If $\mathfrak S_\alpha(H)$ is empty, then so is $\mathfrak S_\beta(H)$,
by hypothesis. In either case, there exists a bijection
\[
\omega_H \colon \Omega_\alpha(H) \to \Omega_\beta(H).
\]

For each $H \le G$ and each orbit $\Delta \in \Omega_\alpha(H)$,
choose representatives $a_{\Delta} \in \Delta$ and
$b_{\Delta} \in \omega_H(\Delta)$. Both representatives have
stabilizer $H$. Define a function $f_{\Delta} \colon \Delta \to \omega_H(\Delta)$ by
\[
f_{\Delta}(\alpha_g(a_{\Delta}))
:= \beta_g(b_{\Delta}),
\qquad\text{for every }
g \in G.
\]
This is well-defined. Indeed, if
$\alpha_g(a_{\Delta}) = \alpha_h(a_{\Delta})$ for some
$g,h \in G$, then $h^{-1}g \in H$, so $h^{-1}g$ also fixes
$b_{\Delta}$, and hence
$\beta_g(b_{\Delta}) = \beta_h(b_{\Delta})$.
By symmetry, $f_{\Delta}$ is bijective. It is also
$G$-equivariant, as is immediate from its definition.

Since the orbits partition $S$ and $T$ and the maps $\omega_H$ pair
the orbits in $S$ with those in $T$, the maps $f_{\Delta}$
combine to give a $G$-equivariant bijection $f \colon S \to T$.
\end{proof}

\begin{example}
\label{exa:01}
Let $X$ be the discrete interval $\llb 1, 6 \rrb \subseteq \mathbb N$,
and let $G$ be the Klein four group, with generators $h$ and $k$.
An action of $G$ on $X$ is determined by assigning commuting
involutions in $\operatorname{Sym}(X)$ to $h$ and $k$.
Define two actions $\alpha$ and $\beta$ by
\[
\begin{array}{c|cc}
       & h & k
\\ \hline
\alpha & (1\,2)(3\,4) & (1\,3)(2\,4)
\\
\beta  & (3\,4)(5\,6) & (1\,2)(5\,6)
\end{array}
\]
where the entries specify $\alpha_h, \alpha_k$ and $\beta_h, \beta_k$,
respectively, in cycle notation. In each row, the two permutations
are commuting involutions, so they determine a unique action of $G$
on $X$.

Every action $\gamma$ of $G$ on $X$ induces an action $\gamma^*$ of
$G$ on the power set $2^X$, defined by
\[
\gamma_g^*(A) := \{\gamma_g(x) : x \in A\}
\qquad\text{for all }g \in G\text{ and }A \subseteq X.
\]
We refer to $\gamma^\ast$ as the \evid{augmentation} of $\gamma$, and for each subgroup $H \le G$ we denote by $\lambda_\gamma(H)$ the number of
orbits of the restriction of $\gamma$ to $H$.

A subset of $X$ is fixed by $H$ under $\gamma^*$ if and only if it
is a union of $H$-orbits under $\gamma$. Hence
\[
|\{A \subseteq X : H \le \operatorname{Stab}_{\gamma^*}(A)\}|
= 2^{\lambda_\gamma(H)}.
\]
On the other hand, it is readily checked that
\[
\lambda_\alpha(H) = \lambda_\beta(H) =
\begin{cases}
6 & \text{if }H = \{1_G\},\\
4 & \text{if }|H| = 2,\\
3 & \text{if }H = G.
\end{cases}
\]

Since $G$ has exactly three subgroups of order $2$, it follows that
\[
|\mathfrak S_{\alpha^*}(H)| = |\mathfrak S_{\beta^*}(H)| =
\begin{cases}
2^6 - 3(2^4 - 2^3) - 2^3 = 32 & \text{if }H = \{1_G\},\\
2^4 - 2^3 = 8 & \text{if }|H| = 2,\\
2^3 = 8 & \text{if }H = G.
\end{cases}
\]
The hypotheses of the preceding lemma are therefore satisfied by
$\alpha^*$ and $\beta^*$. In particular, there exists an $(\alpha^\ast, \beta^\ast)$-equivariant permutation $f$ of $2^X$.
\end{example}
\section{Two non-isomorphic nilpotent semigroups}
\label{sect:03}

Let $G$ be a finite group, let $X$ be a non-empty finite set, and let
$\gamma\colon G\times X\to X$ be an action of $G$ on $X$. For each
$x\in X$ and $g\in G$, introduce formal symbols
\[
a_x,\ b_x,\ p_g,\ q_g,\ c_{g,x},\ d_{g,x},\ e_{g,x},
\]
all distinct from one another, and let
\[
A := \{a_x: x \in X\}, 
\quad
B := \{b_x: x \in X\}, 
\quad
P := \{p_g: g \in G\}, 
\quad
Q := \{q_g: g \in G\},
\]
and
\[
C := \{c_{g,x}: g \in G,\ x \in X\}, 
\quad
D := \{d_{g,x}:g \in G,\ x \in X\},
\quad
E := \{e_{g,x}: g \in G,\ x \in X\}.
\]
Adjoin a new element $0$ not in any of the previous sets, and define
\[
S_\gamma := A \cup B \cup P \cup Q \cup C \cup D \cup E \cup \{0\}.
\]
We endow $S_\gamma$ with a binary operation (written multiplicatively)
by declaring that the only non-zero products are those in the following
table, for all $g \in G$ and $x \in X$:

\[
\begin{array}{c|cc}
       & p_g & q_g 
\\ \hline
a_x    & c_{g,x} & d_{g,x}
\\
b_x    & e_{g,x} & c_{g,\gamma_g(x)}
\end{array}
\]

Every product of two elements of $S_\gamma$ belongs to
$C \cup D \cup E \cup \{0\}$, and every product involving an element of
this set is zero. Therefore,
\[
(xy)z = x(yz)= 0, 
\qquad \text{for all } x, y, z \in S_\gamma.
\]
Since $X$ is non-empty and hence not all binary products are zero, $S_\gamma$ is a $3$-nilpotent semigroup. We call $S_\gamma$ the
\evid{3-nilpotent semigroup induced by $\gamma$}, as the names of the formal
symbols involved in the construction do not affect its isomorphism type.

\begin{lemma}
\label{lem:trivial-orbits-invariant}
Let $\alpha$ and $\beta$ be actions of a group $G$ on a set $X$, and let $S_\alpha$ and $S_\beta$ be the $3$-nilsemigroups induced by these actions. If $S_\alpha \cong S_\beta$, then $\alpha$ and $\beta$ have the same number of trivial orbits (here, an orbit is said to be trivial if it contains one element).
\end{lemma}

\begin{proof}
Let $\gamma$ be an action of $G$ on $X$ and $\phi$ be an isomorphism $S_\alpha \to S_\beta$. Denote by $L_\gamma$ the set of all $u \in S_\gamma$ such that $uS_\gamma \ne \{0\}$, and for each $u \in S_\gamma$ put 
\[
L_\gamma(u) := uS_\gamma \setminus \{0\}.
\]

Fix $s, t \in S_\gamma$. Since $\phi(0) = 0$, we have $st \ne 0$ in $S_\alpha$ if and only if $\phi(s) \phi(t) \ne 0$ in $S_\beta$. Thus
\begin{equation}
\label{lem:trivial-orbits-invariant:eq(1)}
L_\beta(\phi(u)) = \phi[L_\alpha(u)],
\qquad\text{for all } u \in S_\alpha.
\end{equation}
Let $\sim_\gamma$ be the binary relation on $L_\gamma$ defined by
\[
s \sim_\gamma t
\quad\Longleftrightarrow\quad
L_\gamma(s) \cap L_\gamma(t) \ne \emptyset.
\]
Since $s \in L_\gamma$ if and only if $L_\gamma(s) \ne \emptyset$, it is clear that $\sim_\gamma$ is reflexive and symmetric. It need not be transitive, so we complete it to an equivalence relation on $L_\gamma$ by taking $\approx_\gamma$ to be its transitive closure. We refer to a class in the quotient of $L_\gamma$ by $\approx_\gamma$ as a $\gamma$-class.

It follows from Eq.~\eqref{lem:trivial-orbits-invariant:eq(1)} that the isomorphism $\phi$ induces a bijection between the $\approx_\alpha$-classes and the $\approx_\beta$-classes,
preserving their cardinalities. 
It remains to show that the cardinality of the $\approx$-classes with two elements is equal to the cardinality of the $\gamma$-orbits with two elements.

To begin, the Cayley table of $S_\gamma$ gives that $uS_\gamma \ne \{0\}$ if and only if $u \in A \cup B$. Accordingly, it is straightforward to check that, for all $x, y \in X$,
\[
L_\gamma(a_x) = \{c_{g,x}, d_{g,x}: g \in G\}
\quad\text{and}\quad
L_\gamma(b_y) = \{c_{g,\gamma_g(y)}, e_{g,x}: g \in G\}.
\]
Now, distinct elements in $A$ have disjoint $L_\gamma$-sets, meaning that $L_\gamma(a_x) \ne L_\gamma(a_y)$ for all $x, y \in X$ with $x \ne y$. The same is true for the elements of $B$. Moreover, if $x, y \in X$, then 
\[
L_\gamma(a_x) \cap L_\gamma(b_y) \ne \emptyset
\quad\Longleftrightarrow\quad
x = \gamma_g(y) \text{ for some }g\in G,
\]
which happens if and only if $x$ and $y$ lie in the same $\gamma$-orbit. Hence, the $\approx_\gamma$-classes are given by
\[
\{a_x: x\in\oo\}
\cup
\{b_y: y \in \oo\}
\]
as $\oo$ ranges over the orbits of $\gamma$.
In particular, this class has cardinality $2$ if and only if
$\oo$ is a singleton. Thus the number of trivial orbits is
the number of $\approx_\gamma$-classes of cardinality $2$, which is
preserved by semigroup isomorphisms (as required).
\end{proof}

We now give an example where the conditions of the previous lemma are satisfied.

\begin{example}
\label{exa:02}
Let $\alpha$ and $\beta$ be the actions of the Klein four group $G$ on the set $\llb 1, 6 \rrb$ already considered in Example~\ref{exa:01}. The $\alpha$-orbits are $\{1,2,3,4\}$, $\{5\}$, and $\{6\}$, whereas the $\beta$-orbits are $\{1,2\}$, $\{3,4\}$, and $\{5,6\}$. By Lemma~\ref{lem:trivial-orbits-invariant}, the $3$-nilpotent semigroups $S_\alpha$ and $S_\beta$ induced by $\alpha$ and $\beta$ are non-isomorphic.
\end{example}

\section{The counterexample}
\label{sec:counterexample}

Let $G$ be the Klein four group, $\alpha$ and $\beta$ be the actions of $G$ on the set $X := \llb 1, 6 \rrb$ considered in Example~\ref{exa:01}, and $f \colon 2^X \to 2^X$ be the equivariant bijection provided by the same example, where $\gamma^\ast$ is the augmentation of an action $\gamma$ of $G$ on $X$ to an action of $G$ on the power set $2^X$. 

We may assume that $f(\emptyset) = \emptyset$. Indeed, both $\emptyset$
and $f(\emptyset)$ are fixed by the induced action of $G$ on $2^Y$,
so we may compose $f$ with the transposition interchanging these two
sets if necessary.

Let $S_\alpha$ and $S_\beta$ be the semigroups constructed in
Example~\ref{exa:02}. For the sake of exposition, we write $\cdot_\gamma$ for the operation of setwise multiplication in the power semigroup $\mathcal P(S_\gamma)$ of $S_\gamma$, and we extend the same operation to the power set of $S_\gamma$ by 
\[
\emptyset \cdot_\gamma Y = Y \cdot_\gamma \emptyset := \emptyset,
\qquad\text{for every }
Y \subseteq S_\gamma.
\]
By construction, $S_\alpha$ and $S_\beta$ have the same underlying set, namely
\[
S := A \cup B \cup P \cup Q \cup C \cup D \cup E \cup \{0\}.
\]
Let $G$ be the Klein four group, let $\alpha$ and $\beta$ be the actions of $G$ on $X := \llb 1, 6 \rrb$ considered in Example~\ref{exa:01}, and let $f \colon 2^X \to 2^X$ be the equivariant bijection provided by the same example.
We may assume that $f(\emptyset) = \emptyset$. Indeed, both $\emptyset$ and $f(\emptyset)$ are fixed by the action $\beta^\ast$ of $G$ on $2^X$, so we may compose $f$ with the transposition interchanging these two sets if necessary.

Let $S_\alpha$ and $S_\beta$ be the semigroups constructed in Example~\ref{exa:02}. We write $\cdot_\gamma$ for setwise multiplication in the power semigroup $\mathcal P(S_\gamma)$ of $S_\gamma$, where $\gamma$ is a placeholder for either $\alpha$ or $\beta$. We extend this operation to the power set of $S_\gamma$ by setting
\[\emptyset \cdot_\gamma Y = Y \cdot_\gamma \emptyset := \emptyset,
\qquad\text{for every }
Y \subseteq S_\gamma.
\]

By construction, $S_\alpha$ and $S_\beta$ share the same underlying set, namely
\[
S := A \cup B \cup P \cup Q \cup C \cup D \cup E \cup \{0\}.
\]
Accordingly, for each $Y \subseteq S$ and $g \in G$, we define
\[
A(Y) := \{ x \in X: a_x \in Y \},
\qquad
B(Y) := \{ x \in X: b_x \in Y \},
\]
and
\[
 \begin{aligned}
C_g(Y) &:= \{ x \in X: c_{g,x} \in Y \}, \\
D_g(Y) &:= \{ x \in X: d_{g,x} \in Y \}, \\
E_g(Y) &:= \{ x \in X: e_{g,x} \in Y \}.
 \end{aligned}
\]
We call these sets the $A$, $B$, $C_g$, $D_g$, and $E_g$ coordinates of $Y$.

For each $g \in G$ and $M,N \subseteq X$, let $\tau_{g,M,N}$ be the permutation of $2^X$ that interchanges the sets $f(M \cup \alpha_g^\ast(N))$ and $f(M) \cup \beta_g^\ast(f(N))$, if they are distinct; otherwise, $\tau_{g,M,N}$ is the identity permutation.
Since $f(\emptyset) = \emptyset$, every $\tau_{g,M,N}$ fixes $\emptyset$. Moreover, the the equivariance of $f$ guarantees that $\tau_{g,M,N}$ is the identity permutation 
whenever $M$ or $N$ is empty.

Now we define a map $\Phi \colon 2^S \to 2^S$ by sending a set $Y \subseteq S$ to the unique $\Phi(Y) \subseteq S$ such that
\[
A(\Phi(Y)) = f(A(Y)),
\qquad
B(\Phi(Y)) = f(B(Y)),
\]
and, for each $g \in G$,
\[
 \begin{aligned}
p_g \in \Phi(Y) & \iff p_g \in Y, \\
q_g \in \Phi(Y) & \iff q_g \in Y, \\
D_g(\Phi(Y)) & = f(D_g(Y)), \\
E_g(\Phi(Y)) & = f(E_g(Y)), \\
C_g(\Phi(Y)) & := \tau_{g,D_g(Y),E_g(Y)}\bigl(f(C_g(Y))\bigr).
 \end{aligned}
\]
We also require that $0 \in \Phi(Y)$ if and only if $0 \in Y$.
We claim that $\Phi$ is a bijection.

Indeed, the $A$, $B$, $D_g$, and $E_g$ coordinates of $Y$ can be recovered from those of $\Phi(Y)$ by applying $f^{-1}$. Once $D_g(Y)$ and $E_g(Y)$ are known, the $C_g$coordinate can be recovered by applying first $\tau_{g,D_g(Y),E_g(Y)}$ and then $f^{-1}$ (note that $\tau^{-1} = \tau$ for every transposition). 

Membership of the elements of $P \cup Q \cup \{0\}$ is preserved by construction.
Moreover, $\Phi(\emptyset) = \emptyset$. Thus $\Phi$ restricts to a bijection from $\mathcal P(S_\alpha)$ to $\mathcal P(S_\beta)$.
It remains to show that
\[
 \label{eq:phi-multiplicative}
\Phi(Y \cdot_\alpha Z) = \Phi(Y) \cdot_\beta \Phi(Z),
\qquad
\text{for all } Y,Z \in \mathcal P(S).
\]

Fix $Y,Z \in \mathcal P(S)$ and put $M := A(Y)$ and $N := B(Y)$. For each $g \in G$, the multiplication table of $S_\alpha$ gives
\[
D_g(Y \cdot_\alpha Z) = \begin{cases} M, & q_g \in Z, \\ \emptyset, & q_g \notin Z, \end{cases}
\qquad
E_g(Y \cdot_\alpha Z) = \begin{cases} N, & p_g \in Z, \\ \emptyset, & p_g \notin Z, \end{cases}
\]
and
\[
C_g(Y \cdot_\alpha Z) = \begin{cases} M \cup \alpha_g^\ast(N), & p_g,q_g \in Z, \\ M, & p_g \in Z,\ q_g \notin Z, \\ \alpha_g^\ast(N), & p_g \notin Z,\ q_g \in Z, \\ \emptyset, & p_g,q_g \notin Z. \end{cases}
\]

The corresponding formulas for $\Phi(Y) \cdot_\beta \Phi(Z)$ are obtained by replacing $M$, $N$, and $\alpha^\ast$ with $f(M)$, $f(N)$, and $\beta^\ast$, respectively. It follows that
\[
D_g\bigl(\Phi(Y \cdot_\alpha Z)\bigr) = D_g\bigl(\Phi(Y) \cdot_\beta \Phi(Z)\bigr)
\]
and likewise for $E_g$. We now check the $C_g$ coordinates. If $p_g,q_g \in Z$, then $D_g(Y \cdot_\alpha Z) = M$ and $E_g(Y \cdot_\alpha Z) = N$. Hence, by the definition of $\tau_{g,M,N}$,
\[
 \begin{aligned}
C_g\bigl(\Phi(Y \cdot_\alpha Z)\bigr) &= \tau_{g,M,N}\bigl(f(M \cup \alpha_g^\ast(N))\bigr) \\
&= f(M) \cup \beta_g^\ast(f(N)) \\
&= C_g\bigl(\Phi(Y) \cdot_\beta \Phi(Z)\bigr).
 \end{aligned}
\]
If at least one of $p_g$ and $q_g$ does not belong to $Z$, then at least one of $D_g(Y \cdot_\alpha Z)$ and $E_g(Y \cdot_\alpha Z)$ is empty. Since $\tau_{g,M,N}$ is the identity permutation whenever $M = \emptyset$ or $N = \emptyset$ (as remarked in the above), we then obtain
\[
C_g\bigl(\Phi(Y \cdot_\alpha Z)\bigr) = f\bigl(C_g(Y \cdot_\alpha Z)\bigr).
\]
In this case $C_g(Y \cdot_\alpha Z)$ is either $M$, $\alpha_g^\ast(N)$, or $\emptyset$. Since 
\[
f(\alpha_g^\ast(N)) = \beta_g^\ast(f(N))
\quad\text{and}\quad
f(\emptyset) = \emptyset, 
\]
we again get
\[
C_g\bigl(\Phi(Y \cdot_\alpha Z)\bigr) = C_g\bigl(\Phi(Y) \cdot_\beta \Phi(Z)\bigr).
\]
Both $\Phi(Y \cdot_\alpha Z)$ and $\Phi(Y) \cdot_\beta \Phi(Z)$ have empty intersection with $A \cup B \cup P \cup Q$.

Finally, since $Y$ and $Z$ are non-empty and the nonzero products in $S_\alpha$ are precisely those whose left factor belongs to $A \cup B$ and whose right factor belongs to $P \cup Q$, we have
\[
0 \notin Y \cdot_\alpha Z \quad \Longleftrightarrow \quad Y \subseteq A \cup B \text{ and } Z \subseteq P \cup Q.
\]
By construction, $\Phi$ preserves this condition and the membership of $0$. Thus
\[
0 \in \Phi(Y \cdot_\alpha Z) \quad \Longleftrightarrow \quad 0 \in \Phi(Y) \cdot_\beta \Phi(Z).
\]
All coordinates of the two sides of Eq.~\eqref{eq:phi-multiplicative} therefore coincide, and this proves that $\Phi$ is a semigroup isomorphism from $\mathcal P(S_\alpha)$ to $\mathcal P(S_\beta)$.
\section*{AI declaration}

The genesis of this work dates back to June 2026, when the third author (C.W.) presented the second author (S.T.) with an idea for tackling the isomorphism problem for finite power semigroups. The idea was to construct a sort of local isomorphism, and C.W. used it to establish a positive answer to the problem for the class of \(2\)-nilpotent semigroups.

Over the following months, including the summer break, there was considerable enthusiasm within the research group about the possibility of pushing this idea further to resolve the problem for the entire class of nilpotent semigroups.

In October 2026, the first author (L.L.) joined the effort and, together with the third author, began investigating the problem with the help of AI. Much to the second author's surprise, they eventually approached him with a short, extremely dense manuscript (less than three pages long) claiming to provide a counterexample. The second author gave it a rather cursory and initially dismissive reading and could make little sense of it.

The three authors then began meeting regularly and discussing the construction in person and online. Through these discussions, they gradually unpacked the construction, generalized it, and re-elaborated its main ideas essentially from scratch. In particular, they broke the argument down into the lemmas, which now form the backbone of the paper. 
\section*{Acknowledgments}

The authors were supported by the 111 Center under Grant No.~D26018 and by the Natural Science Foundation of Hebei Province under Grant No.~A2023205045.

% Bibliography

\end{document}